\documentclass[11pt,a4paper]{article}
\usepackage[T1]{fontenc}
\usepackage{lmodern,amsmath,amssymb,amsthm,microtype}
\usepackage[hmargin=26mm,vmargin=24.5mm]{geometry}
\usepackage{xcolor}
\usepackage[shortlabels]{enumitem}
\usepackage{tikz}
\usepackage[colorlinks=true,allcolors=black,hypertexnames=false]{hyperref}
\usepackage[final]{showkeys} 
\hypersetup{pdftitle={On the algebraic fundamental groups of complex algebraic
            surfaces of general type with K\textunderscore S\textasciicircum 2 < 4 chi(O\textunderscore S)},
            pdfauthor={Xiang Chen, Yifan Chen, Songbo Ling and Han Zhang}}
\newtheorem{theorem}{Theorem}[section]
\newtheorem{corollary}[theorem]{Corollary}
\newtheorem{lemma}[theorem]{Lemma}
\newtheorem{lem}[theorem]{Lemma}
\theoremstyle{definition}
\newtheorem*{petrakievremark}{Remark}
\theoremstyle{plain}
\numberwithin{equation}{section}
\newcommand{\lemref}[1]{Lemma~\ref{#1}}
\newcommand{\mO}{\mathcal{O}}
\newcommand{\wt}{\widetilde}
\newcommand{\ev}{\operatorname{ev}}
\newcommand{\partproof}[1]{\par\smallskip\noindent\emph{#1.}\enspace\ignorespaces}
\newcommand{\PP}{\mathbb P}
\newcommand{\C}{\mathbb C}
\newcommand{\OO}{\mathcal O}
\newcommand{\rank}{\operatorname{rank}}
\newcommand{\alg}{\mathrm{alg}}
\newcommand{\et}{\textnormal{\'etale}}
\begin{document}
\par\begingroup\centering
{\Large\bfseries\color{black}
On the algebraic fundamental groups of complex algebraic surfaces
of general type with $K_S^2<4\chi(\mO_S)$\par}
\smallskip
{\large Xiang Chen, Yifan Chen, Songbo Ling and Han Zhang\par}
\par\endgroup
\medskip

\begin{abstract}
Let $S$ be a smooth minimal complex projective surface of general type.
We prove that if $K_S^2<4\chi(\mathcal{O}_S)$, then either the algebraic
fundamental group of $S$ is finite or there is a connected finite
Galois \'etale cover $S'\to S$ and a fibration $S'\to B$ onto a smooth
curve of positive genus inducing an isomorphism on algebraic
fundamental groups. This settles a conjecture of Reid.
We also prove that if the canonical map of $S$ is birational onto
its image $\Sigma$ and $K_S^2<4p_g(S)+q(S)-12$, then the intersection
of all quadrics through $\Sigma$ has a unique threefold component
containing $\Sigma$, as conjectured by Reid.
\end{abstract}

\begingroup
\renewcommand{\thefootnote}{}
\footnotetext{%
}
\endgroup

\section{Introduction}\label{intro}

We work over $\C$ throughout this paper, unless otherwise stated.
Let $S$ be a smooth connected minimal projective surface of general type.
For a smooth connected projective variety $V$, we write
\begin{equation}
 {\color{black}\pi_1^{\alg}(V)=\widehat{\pi_1^{\mathrm{top}}(V)}},\qquad
 \chi(V)=\chi(\OO_V),\qquad q(V)=h^1(V,\OO_V). \notag
\end{equation}
By a fibration we mean a surjective morphism with connected fibers.

It is natural to ask how the numerical invariants of $S$ restrict its
fundamental group. Horikawa \cite[Theorem~3.4]{Horikawa} proved that $S$ is
simply connected if $K_S^2=2p_g(S)-4$. More generally, Reid
\cite[Conjecture~4]{Reid79} conjectured that if $K_S^2<4\chi(S)$, then
${\color{black}\pi_1^{\alg}(S)}$ is either finite or, up to finite extensions, the algebraic
fundamental group of a curve of positive genus.

Suppose that $K_S^2<4\chi(S)$ and that $S$ admits an irregular \et\
cover. Since $K^2/\chi$ is invariant under finite \et\ covers, the
Albanese image of such a cover is a curve by Pardini's Severi inequality
\cite[Theorem~2.1]{Severi}. Applying Xiao's result on fibrations of
low slope \cite[Theorem~1]{Xiao}, Mendes Lopes and Pardini
\cite[Proposition~5.3.3]{MP11} proved that, after a suitable finite
\et\ cover, the Albanese fibration induces an epimorphism on algebraic
fundamental groups with kernel of order at most two.

As observed in \cite[Remark~5.3.4]{MP11}, it remains to consider the case
\begin{equation}
 q(Y)=0\quad\text{for every connected finite \et\ cover }Y\to S.
 \tag{N}\label{N}
\end{equation}
Under \eqref{N}, Mendes Lopes and Pardini \cite[Theorem~1.3]{MP} proved
that $|{\color{black}\pi_1^{\alg}(S)}|\le9$ if $K_S^2<3\chi(S)$.
Their proof uses, in particular, Xiao's uniqueness theorem for
hyperelliptic pencils under suitable numerical assumptions
\cite[Theorem~1]{XiaoHyp}.
They also showed that the order is at most $5$ if
$K_S^2\le3\chi(S)-2$, with equality only for numerical Godeaux surfaces
\cite[Theorem~1.1]{MPorder}.
Moreover, Ciliberto, Mendes
Lopes and Pardini \cite[Theorem~1.2]{CMP} showed that in this range
the orders $8$ and $9$ occur only for numerical Campedelli surfaces.
Mendes Lopes and Pardini \cite[Theorem~3.1]{MP9}
classified the latter surfaces with fundamental group of order $9$,
whereas Mendes Lopes, Pardini and Reid \cite{MPR8} showed that
the canonical model of the universal cover in the case of order~$8$
is a complete intersection of four quadrics in $\PP^6$.

For surfaces with $p_g(S)=0$ and $K_S^2=3$,
Mendes Lopes and Pardini \cite[Theorem~1.2]{MP} proved that
condition \eqref{N} holds. In \cite[Corollary~7.2]{MP3}
they constructed examples with fundamental group isomorphic to
$\mathbb{Z}_2^2\times\mathbb{Z}_4$.
Bauer and Catanese \cite[Theorem~1.5]{BC} constructed further examples
with fundamental groups of order~$16$, including a new isomorphism type.

The main purpose of this paper is to prove the finiteness of ${\color{black}\pi_1^{\alg}(S)}$
under \eqref{N} for $3\chi(S)\le K_S^2<4\chi(S)$, as asked in
\cite[p.~191]{MP}. More precisely, we prove the following.

\begin{theorem}\label{main}
Suppose that $K_S^2<4\chi(S)$. Then exactly one of the following holds.
\begin{enumerate}
\item[\textup{(1)}] Condition \eqref{N} holds and ${\color{black}\pi_1^{\alg}(S)}$ is finite.
\item[\textup{(2)}] There is a connected finite Galois \et\ cover $S'\to S$ and a fibration
$S'\to B$ onto a smooth projective curve of positive genus inducing an
isomorphism ${\color{black}\pi_1^{\alg}(S')}\simeq{\color{black}\pi_1^{\alg}(B)}$.
\end{enumerate}
\end{theorem}

In proving Theorem~\ref{main}, we also settle a conjecture of Reid
\cite[Conjecture~0.2]{Reid90} on the quadrics through the canonical
image. Konno \cite[Theorems~8.3 and~8.4]{Konno} proved the conjecture
for regular even surfaces and for surfaces with a pencil of trigonal
curves or plane quintics. Ciliberto, Mendes Lopes and Pardini
\cite[Theorem~3.5(i)]{CMP} proved it when $K_S^2=3p_g(S)-5$,
$p_g(S)\ge8$ and $|K_S|$ is base point free.
{\color{black} We prove the stronger version suggested by Reid
\cite[(1.6)(ii)]{Reid90}.}

\begin{theorem}\label{thm:quadrics}
Suppose that the canonical map of $S$ is birational onto its image
$\Sigma$ and that {\color{black}$K_S^2<4p_g(S)+q(S)-12$}. Then the intersection of all
quadrics through $\Sigma$ has a unique threefold component containing
$\Sigma$.
\end{theorem}

{\color{black} The key ingredient in the proof is Lemma~\ref{points} on
quadrics through points in symmetric position. In the context of higher
Castelnuovo theory \cite{EGH}, it gives a strengthening of Petrakiev's
Weak Conjecture~2.10 \cite[\S3.3 of the preprint]{Petrakiev}: the base
scheme of the quadrics is smooth of dimension one at each of the points.
This result is independent of the surface-theoretic applications.}

{\color{black} Theorem~\ref{main} has the following consequence, answering a
question of Mendes Lopes and Pardini \cite[p.~191]{MP}; see also the
introductions of \cite{BCGP,BFNP}.
\begin{corollary}\label{cor:pg0K3}
Let $S$ be a smooth minimal complex projective surface of general type
with $p_g(S)=0$ and $K_S^2=3$. Then $\pi_1^{\alg}(S)$ is finite.
\end{corollary}
\begin{proof}
By \cite[Theorem~1.2]{MP}, condition \eqref{N} holds. In particular,
$q(S)=0$ and $K_S^2=3<4\chi(S)=4$. The assertion follows from
Theorem~\ref{main}.
\end{proof}
The finiteness of the topological fundamental group in this case is a
stronger question (cf.~\cite[Introduction]{BCGP}). Moreover, Bauer, Catanese
and Pignatelli \cite[Question~8(3)]{BCP} asked whether its order is at most~$16$.}

\partproof{Outline of the proofs}
Following Reid \cite[(1.5)]{Reid90}, we take a general linear section
$\Gamma$ of codimension two of $\Sigma$. The cubic identity
\eqref{cubic} deduced from Lemma~\ref{lin} implies that the
quadrics through $\Gamma$ cut out a smooth curve locally at each point
of $\Gamma$. This gives Theorem~\ref{thm:quadrics}. If $q(S)=0$, a
resolution of the threefold is rationally connected.

Under \eqref{N}, let $Y\to S$ be a Galois \et\ cover of large degree.
Since $K_S^2<4\chi(S)$ {\color{black}and $q(Y)=0$}, we have $K_Y^2<4p_g(Y)-12$.
If the canonical
map of $Y$ is birational, we apply the above results to $Y$. Otherwise
its canonical image is rational. Lemma~\ref{action} and the uniform
Jordan theorem \cite[Corollary~3.9]{Jordan} then reduce the problem to
the finiteness of $H_1(Z,\mathbb{Z})$ for finitely many covers $Z\to S$
of bounded degree.

\section{A linear algebra lemma}\label{linear}

{\color{black}
Let $U$ be a set of $n$ labels. {\color{black} Let $G$ act on a field $F$
by automorphisms and on $U$ via a surjection $G\to\mathfrak S_U$.}
The induced semilinear action on $F^U$ is given by
$(\sigma v)_{\sigma i}=\sigma(v_i)$.
{\color{black} An action of $G$ on an $F$-vector space is semilinear if
each $\sigma\in G$ acts additively and satisfies
$\sigma(\lambda w)=\sigma(\lambda)\sigma w$ for all scalars $\lambda\in F$
and vectors $w$.}
For a subspace $K\subseteq F^U$
put $K_i=\{v\in K:v_i=0\}$ and $K_{ij}=K_i\cap K_j$.
Use the same convention for other subspaces of $F^U$.
{\color{black} For any $F$-vector space $E$ with a semilinear action of $G$,
the dual action on $E^*$ is given by
$(\sigma f)(\sigma w)=\sigma(f(w))$ for $f\in E^*$ and $w\in E$.}

\begin{lem}\label{lin}
Let $E$ be an $F$-vector space of dimension $m\le n-3$
{\color{black} with a semilinear action of $G$} and let $K\subseteq F^U$
{\color{black} be a $G$-stable subspace of dimension at least $m+2$}.
Put $L=F^U$. {\color{black} For each $i\in U$, let $C_i:K_i\to E$
and $B_i:L_i\to E^*$ be linear maps.} For each $i\ne j$
let $S_{ij}=S_{ji}$ be a bilinear form on $K\times L$, with
\begin{equation}\label{factor}
 S_{ij}(v,z)=B_j(z)(C_i(v))\qquad(v\in K_i,\ z\in L_j).
\end{equation}
{\color{black} Assume that the three families are equivariant, i.e.,
for every $\sigma\in G$ and all arguments in the respective domains,
\[
 C_{\sigma i}(\sigma v)=\sigma C_i(v),\qquad
 B_{\sigma j}(\sigma z)=\sigma B_j(z),\qquad
 S_{\sigma i,\sigma j}(\sigma v,\sigma z)=\sigma(S_{ij}(v,z)).
\]}
Write $\ell=\rank B_j$, independent of $j$. Then there exist a set
$A\subseteq U$ of at least $\ell+2$ labels and subspaces
$K'\subseteq K$, $L'\subseteq L$ with the following properties.
\begin{enumerate}
\item The products $v_a z_a$ on $K'\times L'$ vanish for $a\notin A$
and are linearly independent for $a\in A$.
\item For distinct $i,j\in A$ the restriction of $S_{ij}$ to
$K'\times L'$ belongs to the span of $v_i z_i$ and $v_j z_j$.
\end{enumerate}
\end{lem}

\begin{proof}
We use the same letters $K,L,E$ for the spaces at the
successive stages. Initially $A=U$. At each stage we have the factorization
\eqref{factor} for distinct $i,j\in A$. Projection to the coordinates in $A$
is injective on each of $K,L$, and $v_a z_a=0$ on $K\times L$ for
$a\notin A$. {\color{black} The current spaces carry semilinear actions of
\[
 G(A)=\{\sigma\in G:\sigma i=i\text{ for all }i\notin A\},
\]
with $K,L$ stable under the action on $F^U$. All current forms and
maps are $G(A)$-equivariant. The homomorphism $G(A)\to\mathfrak S_A$
is surjective, since any permutation of $A$ extends by the identity
on $U\setminus A$.}
In particular, the coordinate functionals
on $A$ are in linear general position on each space. Indeed they
span the dual by injectivity, and every subset of the same size
has the same rank by symmetry.

Put $s=|A|$ and $e=\dim E$. We preserve
\begin{equation}\label{slack}
 s-e\ge3,\qquad \dim K+\dim L-s-e\ge2.
\end{equation}
{\color{black} Initially the two left-hand sides are $n-m$ and
$\dim K-m$, respectively. Since both dimensions are at most $s$,}
we have $\dim K,\dim L\ge e+2$. Let
$a=\rank C_i$, $b=\rank B_i$, independent of the remaining
label $i$. If either is zero, stop. Otherwise order the two
factors so that $a\le b$. For $a=b$ put a space of dimension
less than $s$ second if one is available. Interchanging the
arguments means transposing all the forms, exchanging $K$ with $L$,
$C$ with $B$, and $E$ with $E^*$.
{\color{black} Via $E=E^{**}$, the transposed form satisfies
$S_{ij}^{\rm t}(v,z)=S_{ji}(z,v)=B_i(v)(C_j(z))$
for $v\in L_i$, $z\in K_j$. Thus transposition preserves
\eqref{factor} and the other conditions.}

Choose $x\in A$. Use the following spaces at the next stage,
writing $\perp$ for the annihilator in $E$.
\[
 A'=A\setminus\{x\},\quad
 K^{\rm new}=\ker(C_x:K_x\to E),\quad
 L^{\rm new}=\begin{cases}
 L_x&\dim L=s,\\
 L&\dim L<s,
 \end{cases}\quad
 E^{\rm new}=B_x(L_x)^\perp .
\]
The new $K$ has $v_x=0$. {\color{black} Projection onto the coordinates
in $A'$ is injective on $K^{\rm new}$ and on $L_x$, since the
projection to $A$ is injective and the $x$-coordinate vanishes there.}
If $L$ is kept unchanged, its projection
away from $x$ is still injective by linear general position.
For $i\ne x$ and $v\in K^{\rm new}_i$, we have
\[
 B_x(z)(C_i(v))=S_{ix}(v,z)=S_{xi}(v,z)=B_i(z)(C_x(v))=0
 \quad(z\in L_{xi}).
\]
Now $B_x(L_{xi})=B_x(L_x)$. In fact the kernel of $B_x$ in $L_x$
is nonzero since $\dim L_x>e$. {\color{black} The kernel is $G(A')$-stable, and a nonzero vector in it
has a nonzero coordinate in $A'$ by injectivity. As $G(A')$ acts
transitively on $A'$, the kernel contains a vector nonzero at $i$.}
Thus this coordinate can be cleared from any preimage. Hence $C_i(v)\in E^{\rm new}$. Restrict
the remaining $B_j$ to functionals on $E^{\rm new}$. This preserves
\eqref{factor}. {\color{black} As $G(A')$ fixes $x$, the new spaces,
maps and restricted forms are $G(A')$-equivariant.}

Here $s$ decreases by one and $e$ by $b\ge1$. {\color{black} Since
$K_x$ and $L_x$ are hyperplanes by linear general position,}
the loss in $\dim K$
is $a+1$, and in $\dim L$ it is $\epsilon=1$ if $\dim L=s$,
zero otherwise. Thus the change in the second left side of
\eqref{slack} is $b-a-\epsilon$. A loss can occur only for $a=b$
with both spaces of dimension $s$, by the choice of order.
Before that loss the left side is $s-e\ge3$. This proves both
inequalities at the new stage.

The process terminates since $e$ decreases strictly. The first
step, if needed, decreases it by at least $\ell$
{\color{black} by the choice $a\le b$}, so there are at
most $1+m-\ell$ steps. At least $n-1-m+\ell\ge \ell+2$ labels remain.
At termination $S_{ij}$ vanishes both on $K_i\times L_j$ and
on $K_j\times L_i$. The coordinate functionals at $i,j$ are
independent on each space since both dimensions are at least two.
Extend these two functionals to a basis of each dual space.
The two vanishing conditions leave only the two coefficients of
$v_i z_i$ and $v_j z_j$.

Finally the products on the remaining labels are independent.
To isolate one label, split the other $s-1$ labels into sets
of sizes at most $\dim K-1$ and $\dim L-1$, possible by
\eqref{slack}. Choose $v,z$ vanishing on the respective sets and
nonzero at the chosen label, by linear general position.
{\color{black} Evaluating a linear relation among the products at such
a pair shows that the coefficient of the chosen label is zero.
Undoing any transpositions gives the required subspaces $K',L'$.}
\end{proof}}

\section{Quadrics through symmetric sets of points}\label{quadrics}

{\color{black}Let $k$ be a field of characteristic zero, and fix an
algebraic closure $\bar{k}$ of $k$.}
For a projective scheme $D\subseteq{\color{black}\PP^r_k}$, let $I_D(t)$ denote the space
of forms of degree $t$ vanishing on $D$, and let $h_D(t)$ denote its codimension in
$H^0({\color{black}\PP^r_k},\mO_{{\color{black}\PP^r_k}}(t))$.
Denote by $B(D)$ the closed subscheme defined by $I_D(2)$.

{\color{black}A geometric point of $\PP^r_k$ means a $\bar{k}$-point.
We identify a finite $\operatorname{Gal}(\bar{k}/k)$-stable set of such points
with the corresponding reduced closed subscheme of $\PP^r_k$.
Its splitting field is the smallest extension of $k$ in $\bar{k}$ over which
all its points are rational. The set is in \emph{symmetric position} if the
Galois group of this field over $k$ induces the full symmetric group on it.}
In particular, subsets of
equal cardinality impose the same number of conditions in each degree.

\begin{lem}\label{points}
{\color{black}Let $\Gamma\subseteq\PP^n_{\bar{k}}$ be a
$\operatorname{Gal}(\bar{k}/k)$-stable set of $N$ distinct points in
symmetric position spanning $\PP^n_{\bar{k}}$.}
Suppose that
\begin{equation}\label{range}
 h_\Gamma(2)=2n+1+m,\qquad 0\le m\le n-3,\qquad N\ge2n+2m+3.
\end{equation}
Then $B(\Gamma)$ is smooth of dimension one at every point of $\Gamma$.
\end{lem}

\begingroup
\color{black}
\begin{petrakievremark}
\lemref{points} strengthens Petrakiev's Weak Conjecture~2.10
{\color{black}\cite[\S3.3, p.~13 of the preprint]{Petrakiev}: we prove that
$B(\Gamma)$ is smooth of dimension one at each $a\in\Gamma$, rather than
only $\dim T_a B(\Gamma)=1$.} The parameters $n$ and $m$ in
\cite[Conjecture~2.10, p.~6]{Petrakiev} correspond to $n+1$ and $m+1$,
respectively, in our notation. {\color{black}This is a local scheme-theoretic
statement, distinct from the conjectured global degree bound.}
\end{petrakievremark}
\endgroup

{\color{black}Let $F_0/k$ be the finite Galois splitting field of $\Gamma$.
By base change for the restriction map on quadrics,
$I_{\Gamma_{F_0}}(2)=I_\Gamma(2)\otimes_k F_0$, hence $B(\Gamma_{F_0})=B(\Gamma)_{F_0}$.}
{\color{black}Let $J$ be the ideal of $B(\Gamma)_{F_0}$ in the local ring of
$\PP^n_{F_0}$ at a point $a\in\Gamma$,} and let $\mathfrak m$ be the maximal ideal of that
ring. The linear parts of the quadrics determine the image of
\[
              J/\mathfrak mJ\longrightarrow\mathfrak m/\mathfrak m^2.
\]
Even if this image has dimension $n-1$, the point $a$ could be isolated
and nonreduced. The kernel $(J\cap\mathfrak m^2)/\mathfrak mJ$ consists of the classes of
elements of $J$ whose linear parts vanish.

We choose coordinates in which $a$ is a vertex and identify quadrics
through $\Gamma$ with relations among vectors in a space of dimension $m$.
The cubic identity of \lemref{cubic-lemma} implies that every relation
avoiding $a$ gives a quadric in $\mathfrak mJ$. It will then suffice to
exhibit $n-1$ independent linear parts and to eliminate the pairs incident
to $a$. In the proof of the identity, the lower bound on $N$ ensures that $K$ satisfies the
dimension hypothesis of \lemref{lin}. The bound $m\le n-3$
ensures that the resulting set of indices is large enough for the
elimination of relations.

\subsection{Coordinates and quadratic relations}

{\color{black}Over $F_0$ we retain the notation $\Gamma$ and $I_\Gamma(2)$,
and put $h=h_\Gamma(2)$, unchanged by scalar extension.}
Choose a nonzero representative $p_b\in F_0^{n+1}$ of each
$b\in\Gamma$. The evaluation map
\[
 \ev_\Gamma^{(2)}:H^0(\PP^n_{F_0},\mO_{\PP^n_{F_0}}(2))
\longrightarrow F_0^\Gamma,\qquad Q\longmapsto (Q(p_b))_{b\in\Gamma}
\]
has kernel $I_\Gamma(2)$ and hence rank $h$. Its coordinate functionals
therefore span a space of dimension $h$. Choosing a basis among them
gives a subset $\Gamma_0\subseteq\Gamma$ of cardinality $h$ imposing
independent conditions on quadrics. Since $\Gamma$ is in symmetric
position, every subset of $h$ points imposes independent conditions
on quadrics.

Now let $\Gamma'\subseteq\Gamma$ consist of any $2n+2m+3$ points.
Since $|\Gamma'|>h$, it contains $h$ points imposing independent
conditions on quadrics. It follows that $h\le h_{\Gamma'}(2)\le h_\Gamma(2)=h$,
and the inclusion $I_\Gamma(2)\subseteq I_{\Gamma'}(2)$ is an equality.
The subgroup {\color{black}of $\operatorname{Gal}(F_0/k)$} fixing the omitted points pointwise induces the full symmetric group on $\Gamma'$.
By transitivity on the original set, it suffices to prove the assertion at one point of
$\Gamma'$. We henceforth denote $\Gamma'$ by $\Gamma$, {\color{black}retaining $F_0$}.

Let $U\subset\Gamma$ be a subset of cardinality $n$, and denote its complement in $\Gamma$ by
$D$. We take the points of $U$ as coordinate vertices and use $U$ as the index set in
\lemref{lin}. {\color{black}Since the original set spans $\PP^n_{F_0}$,
by symmetry every $n+1$ of its points span $\PP^n_{F_0}$, also after truncation.}
Choose a linear form
$\lambda$ over $k$ that does not vanish at any point of $\Gamma$. For each $b\in\Gamma$,
normalize $p_b$ by requiring $\lambda(p_b)=1$. Complete $(p_i)_{i\in U}$ to a basis by choosing
a vector $p_0$ over $k$ outside the $F_0$-span of these vectors. Both choices are possible
because $k$ is infinite. Let $(y,(x_i)_{i\in U})$ be the basis dual to $(p_0,(p_i)_{i\in U})$.
The hyperplane $\{y=0\}$ is
spanned by $U$, so $y(b)\ne0$ for $b\in D$. Moreover, $D$ spans ${\color{black}\PP^n_{F_0}}$,
as $|D|=n+2m+3$.

Let $G$ be the setwise stabilizer of $U$ in the subgroup fixing the
omitted points pointwise. Then $G\to\mathfrak S_U$ is surjective.
For $\sigma\in G$, the normalization gives $\sigma p_b=p_{\sigma b}$.
Since $\sigma p_0=p_0$, the induced action on linear forms satisfies
\[
                      \sigma y=y,\qquad \sigma x_i=x_{\sigma i}.
\]
Let $S_d$ be the space of homogeneous polynomials of degree $d$ over $F_0$, and denote by
$\ev_b^{(d)}$ the functional on $S_d$ given by evaluation at $p_b$. In particular,
$\sigma\ev_b^{(d)}=\ev_{\sigma b}^{(d)}$. Let $V$ be the image of the
injective evaluation map $S_1\to F_0^D$. In the quotient space $F_0^D/V$, define
\[
 u_{ij}=\big[(x_ix_j/y)|_D\big]\quad(i\ne j),\qquad
 T=\langle u_{ij}:i\ne j\rangle.
\]
Thus, $u_{ji}=u_{ij}$ and $\sigma u_{ij}=u_{\sigma i,\sigma j}$.

For $H\subseteq U$, let $\binom H2$ be the set of unordered pairs in $H$.
Let $M(U)$ be the $F_0$-vector space with basis $e_{ij}=e_{ji}$ indexed by
$\binom U2$. Denote by $M(H)$ the subspace spanned by the basis vectors
indexed by $\binom H2$. Define
\[
 \pi:M(U)\longrightarrow T,\quad e_{ij}\longmapsto u_{ij},
 \qquad \mathcal R(H)=\ker(\pi|_{M(H)}).
\]
Let $q=\sum_{i<j}q_{ij}e_{ij}$ be an element of $M(U)$, with the convention
$q_{ji}=q_{ij}$. The vertex support of $q$ is the union of the pairs
$\{i,j\}$ for which $q_{ij}\ne0$. Thus, $\mathcal R(H)$ consists of the
relations whose vertex support is contained in $H$. We say that $q\in\mathcal R(U)$
\emph{avoids} $a$ if $q_{ia}=0$ for all $i\ne a$. Such relations form the subspace
$\mathcal R_a:=\mathcal R(U\setminus\{a\})$. The action on $M(U)$ is given by
$\sigma(q_{ij}e_{ij})=\sigma(q_{ij})e_{\sigma i,\sigma j}$, so
$\sigma\mathcal R(H)=\mathcal R(\sigma H)$.

For $q\in\mathcal R(U)$, the condition $\pi(q)=0$ means that the function
$\sum_{i<j}q_{ij}(x_ix_j/y)|_D$ is the restriction of a linear form $R_q$.
This form is unique since $D$ spans ${\color{black}\PP^n_{F_0}}$. Multiplication by $y$ on $D$
gives the quadric
\begin{equation}\label{Q}
 Q_q=\sum_{i<j}q_{ij}x_ix_j-yR_q\in I_2:=I_\Gamma(2),
\end{equation}
which vanishes at the vertices as well. Conversely, evaluation at the
vertices excludes the terms $x_i^2$ from any quadric in $I_2$. To recover the corresponding
relation, express the quadric as in \eqref{Q} and divide by $y$ on $D$. It follows that the
assignment $q\mapsto Q_q$ induces a $G$-equivariant linear isomorphism
\[
\mathcal R(U)\simeq I_2.
\]
In particular,
\[
 \dim T=\binom n2-\dim I_2=\binom n2-\binom{n+2}2+h=m.
\]
For $q\in\mathcal R_a$, the sum in \eqref{Q} contains no $x_a$. It remains
to determine whether $x_a$ can occur in $R_q$.

\subsection{The cubic identity}

Let $V_a=\langle y,x_i:i\ne a\rangle\subset S_1$ be the space of linear
forms vanishing at the vertex $a$. Denote by $V_aI_2\subset S_3$ the span
of their products with elements of $I_2$.

\begin{lem}[Cubic identity]\label{cubic-lemma}
For every $a\in U$ and every $q\in\mathcal R_a$, one has
\begin{equation}\label{cubic}
                           x_aQ_q\in V_aI_2.
\end{equation}
\end{lem}

\begin{proof}
\emph{Step 1. Passage to the generic point.}
Let $W_a\subseteq S_3^*$ be the annihilator of $V_aI_2$. For fixed $q\in\mathcal R_a$,
it suffices by duality to prove that the linear function
$f\mapsto f(x_aQ_q)$ on $W_a$ vanishes at its generic point. We make
these choices simultaneously in order to retain the $G$-action.

Let $W=\prod_{a\in U}W_a$ and $F=F_0(W)$. Let $P_a$ be the $a$-th
component of the generic point of $W$. Since $\sigma W_a=W_{\sigma a}$,
the action on the product induces a semilinear action on its coordinate
ring and hence an action by field automorphisms on $F$. On linear coordinate functions, the
action is given by
\[
  \big[(f_b)_b\mapsto f_a(H)\big]\ \longmapsto\
  \big[(f_b)_b\mapsto f_{\sigma a}(\sigma H)\big]\qquad(H\in S_3).
\]
In particular, $P_{\sigma a}(\sigma H)=\sigma(P_a(H))$. We now extend
scalars from $F_0$ to $F$ and retain the notation for all spaces and
maps. For each $H\subseteq U$, the exactness of scalar extension gives
$\ker((\pi|_{M(H)})\otimes_{F_0}F)=\mathcal R(H)\otimes_{F_0}F$. We return to relations over $F_0$ at the end.

\smallskip\noindent
\emph{Step 2. Correction by evaluations on $D$.}
For $v\in F^U$, let $P_v$ be the linear functional on $S_3$ defined by $P_v=\sum_{a\in
U}v_aP_a$. To apply \eqref{Q},
we need a functional on the cubics which vanishes on $yS_2$ and agrees with
$P_v$ on $S_1I_2$. Subtracting a linear combination of evaluations on $D$
preserves the latter restriction. We determine a subspace of parameters
$v$ for which such a correction exists.

For $Z\subseteq\Gamma$, set $H_Z=\langle\ev_b^{(2)}:b\in Z\rangle$.
The dual of the evaluation map on $\Gamma$ has an image $H_\Gamma=I_2^\perp$, which has dimension
$h$. Since $y\in V_a$ for every $a$, the functional $P_v(y\,\cdot)$ annihilates $I_2$. We thus
obtain an equivariant map
\[
 \Phi:F^U\longrightarrow H_\Gamma/H_D,\qquad
 v\longmapsto[P_v(y\,\cdot)].
\]
Since $\Phi$ is equivariant, $K=\ker\Phi$ is $G$-stable. The quadratic evaluations on $D$ are
independent, because $h-|D|=n-m-2\ge1$. It follows that
\[
               \dim K\ge n-(h-|D|)=n-(n-m-2)=m+2.
\]
For $v\in K$, let $d_b(v)$($b\in D$) be the coefficients in the expansion $P_v(y\,\cdot)=\sum_{b\in D}d_b(v)\ev_b^{(2)}$.
The coefficients are unique and linear in $v$. Since $y$ is nonzero on
$D$, the identity $\ev_b^{(3)}(yH)=y(b)\ev_b^{(2)}(H)$ gives the required
correction functional
\[
             \wt P_v=P_v-\sum_{b\in D}\frac{d_b(v)}{y(b)}\ev_b^{(3)}.
\]
Indeed,
\[
         \wt P_v|_{yS_2}=0,\qquad \wt P_v|_{S_1I_2}=P_v|_{S_1I_2}.
\]
The uniqueness gives $d_{\sigma b}(\sigma v)=\sigma(d_b(v))$ and hence
$\wt P_{\sigma v}=\sigma\wt P_v$.

\smallskip\noindent
\emph{Step 3. Factorization through $T^*$.}
For $z\in L=F^U$, set $x(z)=\sum_c z_c x_c$. Consider the bilinear forms
\[
 S_{ij}(v,z)=\wt P_v(x_ix_jx(z))\qquad(v\in K,\ z\in L,\ i\ne j).
\]
For $v\in K_i$ and $Q\in I_2$, we have
\[
 \wt P_v(x_iQ)=P_v(x_iQ)=\sum_{a\ne i}v_aP_a(x_iQ)=0,
\]
because $x_i\in V_a$ for $a\ne i$. It follows that the assignment
\[
                 u_{jc}\longmapsto\wt P_v(x_ix_jx_c)\qquad(j\ne c)
\]
defines an element $C_i(v)$ in $T^*$. Indeed, for $q\in\mathcal R(U)$,
\[
 \sum_{j<c}q_{jc}\wt P_v(x_ix_jx_c)
       =\wt P_v(x_iQ_q)+\wt P_v(yx_iR_q)=0
\]
by the preceding vanishing and Step~2. This verifies the compatibility with
all relations, including those involving $u_{ic}$ or $u_{ji}$.

Set $E=T^*$ and identify $E^*$ with $T$. Define
$B_j:L_j\to T$ by $B_j(z)=\sum_{c\ne j}z_cu_{jc}$. For $v\in K_i$
and $z\in L_j$, the condition $z_j=0$ gives
\[
 B_j(z)(C_i(v))=\sum_{c\ne j}z_c\wt P_v(x_ix_jx_c)=S_{ij}(v,z).
\]
Both maps are linear, and $S_{ij}=S_{ji}$ by commutativity. On the generators,
\[
 C_{\sigma i}(\sigma v)(u_{\sigma j,\sigma c})
      =\sigma\big(C_i(v)(u_{jc})\big).
\]
Likewise, $\sigma u_{jc}=u_{\sigma j,\sigma c}$ gives the equivariance of $B_j$,
and $x(\sigma z)=\sigma x(z)$ gives the equivariance of $S_{ij}$. Since
$\dim E=m$ and $\dim K\ge m+2$, all the hypotheses of \lemref{lin} hold.

For $q\in\mathcal R(U)$, \eqref{Q} and the two restrictions in Step~2 yield
\begin{equation}\label{compare}
\begin{aligned}
 \sum_{i<j}q_{ij}S_{ij}(v,z)
   &=\wt P_v\big(x(z)(Q_q+yR_q)\big)\\
   &=P_v(x(z)Q_q)=\sum_{a\in U}v_az_aP_a(x_aQ_q),
\end{aligned}
\end{equation}
where the last equality follows from $x(z)-z_ax_a\in V_a$.

\begin{table}[htbp]
\centering
\caption{The data of \lemref{lin} in the proof of \lemref{cubic-lemma}.}
\label{tab:application}
\smallskip
\small
\renewcommand{\arraystretch}{1.24}
\begin{tabular*}{\linewidth}{@{}l@{\extracolsep{\fill}}ll@{}}
\hline
\S\ref{linear} & Realization in \S\ref{quadrics} & Role in the proof\\
\hline
$U$ & $n$ vertices of $\Gamma$ & Indices of the coordinates $x_i$\\
$K$ & $\ker(F^U\xrightarrow{\Phi} H_\Gamma/H_D)$ & Parameters for $\wt P_v$\\
$L$ & $F^U$ & Coefficients of $x(z)$\\
$E,\ E^*$ & $T^*,\ T$ & Duality pairing in \eqref{factor}\\
$C_i(v)$ & $u_{jc}\mapsto\wt P_v(x_ix_jx_c)$ & Functional on the span of the $u_{jc}$\\
$B_j(z)$ & $\sum_{c\ne j}z_cu_{jc}$ & Combination of entries in row $j$\\
$S_{ij}$ & $(v,z)\mapsto\wt P_v(x_ix_jx(z))$ & Summand in \eqref{compare} with weight $q_{ij}$\\
$\ell$ & $\dim\langle u_{jc}:c\ne j\rangle$ & Rank of each row\\
\hline
\end{tabular*}
\end{table}

\smallskip\noindent
\emph{Step 4. Comparison of coefficients.}
Applying \lemref{lin} to the data in Table~\ref{tab:application}, we obtain a subset
$A\subseteq U$ with $|A|\ge\ell+2$ and subspaces $K'\subseteq K$ and $L'\subseteq L$ such that,
for distinct $i,j\in A$,
\[
       S_{ij}|_{K'\times L'}=\alpha_{ij}v_iz_i+\beta_{ij}v_jz_j.
\]
For $a\in U$, let $\Lambda_a:\mathcal R_a\to F$ be the linear functional
$q\mapsto P_a(x_aQ_q)$. We first obtain
\[
        \Lambda_a|_{\mathcal R(A\setminus\{a\})}=0\qquad(a\in A).
\]
Indeed, for $q\in\mathcal R(A\setminus\{a\})$, the left side of
\eqref{compare} on $K'\times L'$ is a combination of $v_tz_t$ with
$t\in A\setminus\{a\}$. On the right side, the products indexed by $U\setminus A$
vanish. Independence of the products indexed by $A$ now gives the assertion
by comparison of the coefficients of $v_az_a$.

\smallskip\noindent
\emph{Step 5. Reduction modulo single-row relations.}
Fix $a\in U$, possibly outside $A$. For $i\ne a$, the relations in
$\mathcal R_a$ supported on row $i$ have the form
$\sum_{j\ne i,a}q_{ij}e_{ij}$ with $\sum_{j\ne i,a}q_{ij}u_{ij}=0$.
Let $\mathcal R_a^{\mathrm{row}}$ be the sum of these subspaces over $i\ne a$.

We first prove that $\Lambda_a$ vanishes on $\mathcal R_a^{\mathrm{row}}$.
Since $\dim K_i\ge m+1$ and $\dim E=m$, we have $\ker C_i\ne0$.
Every nonzero vector in this kernel has a nonzero coordinate away from $i$.
By transitivity of the stabilizer of $i$ on $U\setminus\{i\}$, we may
choose $v\in\ker C_i$ with $v_a\ne0$. Let $z$ be the coordinate vector at
$a$. For $j\ne i,a$, we have $z\in L_j$, so
$S_{ij}(v,z)=B_j(z)(C_i(v))=0$. For a relation $q$ on row $i$,
\eqref{compare} on the original $K\times L$ thus gives
\[
                0=\sum_{j\ne i,a}q_{ij}S_{ij}(v,z)=v_a\Lambda_a(q).
\]
The assertion follows by linearity.

The entries $\{u_{ij}:j\ne i\}$ span a $\ell$-dimensional space $\operatorname{im}B_i$. By
symmetry under the stabilizer of $i$, any $\ell$ of these entries form a basis. If $i\in H$,
then the entries in row $i$ indexed by $H\setminus\{i\}$ span the row as soon as
$|H|\ge\ell+1$. This explains the choice of $|H|$ in the following claim.

\smallskip\noindent
\emph{Claim.} If $H\subseteq U\setminus\{a\}$ and $|H|=\ell+1$, then
\[
             \mathcal R_a=\mathcal R_a^{\mathrm{row}}+\mathcal R(H).
\]

\noindent
We prove that $M(U\setminus\{a\})$ is generated modulo
$\mathcal R_a^{\mathrm{row}}$ by the pairs in $H$. When $\ell=0$, every
$u_{ij}$ is zero and each $e_{ij}$ with $i,j\ne a$ is itself a single-row
relation. Suppose $\ell>0$.

First, let $i$ and $j$ be distinct indices outside $H\cup\{a\}$. Choose $H_0\subset H$ of size
$\ell$.
The expansion of $u_{ij}$ in the basis of row $i$ indexed by $H_0$ gives
\[
 u_{ij}=\sum_{t\in H_0}\lambda_tu_{it}
 \quad\Longrightarrow\quad
 e_{ij}\equiv\sum_{t\in H_0}\lambda_te_{it}
                      \pmod{\mathcal R_a^{\mathrm{row}}}.
\]
Indeed, the difference is a relation in row $i$ avoiding $a$. Each pair on
the right has one endpoint in $H$.

Next, suppose that $t\in H$ and $i\notin H\cup\{a\}$. In row $t$, the entries
indexed by $H\setminus\{t\}$ form a basis. Hence,
\[
 u_{ti}=\sum_{r\in H\setminus\{t\}}\mu_ru_{tr}
 \quad\Longrightarrow\quad
 e_{it}=e_{ti}\equiv\sum_{r\in H\setminus\{t\}}\mu_re_{tr}
                      \pmod{\mathcal R_a^{\mathrm{row}}}.
\]
The difference is a relation on row $t$ avoiding $a$. Every pair
on the right lies in $\binom H2$.

Apply these two substitutions to $q\in\mathcal R_a$, and we have that
\[
q_H\in M(H),~q-q_H\in\mathcal R_a^{\mathrm{row}}.
\] Since the latter space is
contained in $\ker\pi$, we have $\pi(q_H)=\pi(q)=0$. Thus,
$q_H\in\mathcal R(H)$. Therefore we proof the claim.

It follows that $\Lambda_a(q)=\Lambda_a(q_H)$. To apply Step~4, we must map both $H$ and the
avoided index $a$ into $A$.
By \lemref{lin},
\[
                        |H\cup\{a\}|=\ell+2\le |A|.
\]
Take a permutation $\sigma\in G$ with $\sigma(H\cup\{a\})\subseteq A$. Then
$\sigma q_H\in\mathcal R(A\setminus\{\sigma a\})$. Applying Step~4 to
this relation and using the  equivariance, we obtain
\[
 0=\Lambda_{\sigma a}(\sigma q_H)
   =P_{\sigma a}(x_{\sigma a}\,\sigma Q_{q_H})
   =\sigma\big(\Lambda_a(q_H)\big).
\]
This proves $\Lambda_a=0$ on $\mathcal R_a$.

Finally, fix a relation $q\in\mathcal R_a$ defined over $F_0$. Take an $F_0$-basis
$f_1,\ldots,f_d$ of $W_a$, and denote by $t_1,\ldots,t_d$ the coordinates of $P_a$ in this
basis. Since $\Lambda_a(q)=0$, we have
\[
 \sum_{\nu=1}^d t_\nu f_\nu(x_aQ_q)=0.
\]
Since $q$ is defined over $F_0$, each coefficient $f_\nu(x_aQ_q)$ belongs to $F_0$.
The algebraic independence of $t_1,\ldots,t_d$ over $F_0$ therefore implies that
\[
 f_\nu(x_aQ_q)=0\qquad (1\le\nu\le d).
\]
It follows by duality that
\[
 x_aQ_q\in W_a^\perp=V_aI_2
\]
over $F_0$, as required.
\end{proof}

\subsection{The local scheme}

\begin{proof}[Proof of \lemref{points}]
We work over $F_0$ and fix $a\in U$. In the chart $x_a=1$, we denote the homogeneous polynomials
and their dehomogenizations by the same letters. Set
\[
R_a={\color{black}\mO_{\PP^n_{F_0},a}},~\mathfrak m=(y,x_i:i\ne a)R_a,~J=I_2R_a.
\]

For $q\in\mathcal R_a$, dehomogenization \eqref{cubic} gives
\[
                       Q_q\in\mathfrak mJ\subseteq\mathfrak m^2.
\]
In particular, if $c$ is a coefficient of $x_a$ in $R_q$, the linear
part of $Q_q$ is $-cy$, so $c=0$. To obtain the generators of $J$, we need to
use the inclusion in $\mathfrak mJ$.

The rank $\ell$ of each row is unchanged under the scalar extension. Fix $i\ne a$. Since $n-2\ge
m\ge\ell$, the entries of row $i$ other than $u_{ia}$ still span the row. We take scalars
$\lambda_{ij}\in F_0$ such that $u_{ia}=\sum_{j\ne i,a}\lambda_{ij}u_{ij}$. The corresponding
quadric is
\[
              Q_i=x_ix_a-\sum_{j\ne i,a}\lambda_{ij}x_ix_j-yR_i .
\]
If $c_i$ denotes the coefficient of $x_a$ in $R_i$, then
\[
Q_i\equiv x_i-c_i y\pmod{\mathfrak m^2}
\]
on the chart $x_a=1$.

The only pair incident to $a$ in $Q_i$ is $\{i,a\}$, with coefficient one.
For any $q\in\mathcal R(U)$, the difference
$Q_q-\sum_{i\ne a}q_{ia}Q_i$ corresponds to a relation in
$\mathcal R_a$. We conclude that
\[
 Q_q-\sum_{i\ne a}q_{ia}Q_i\in\mathfrak mJ,\qquad
 J=(Q_i:i\ne a)R_a+\mathfrak mJ .
\]
By Nakayama's lemma, the quadrics $\{Q_i\}$ generate $J$. Their differentials
$dx_i-c_i\,dy$ are independent, since the coefficients of the $dx_j$
form an identity matrix. In particular, the map
$J/\mathfrak mJ\to\mathfrak m/\mathfrak m^2$ is injective.
By the Jacobian criterion, these $n-1$ equations cut out a smooth curve
at $a$ in ${\color{black}\PP^n_{F_0}}$. Transitivity on the original set of points gives
the result at every point of {\color{black}the original $\Gamma$ over $F_0$.
Smoothness of relative dimension one descends by faithful flatness to $k$}.
\end{proof}

\section{The canonical image and its quadrics}\label{canonical}

We prove Theorem~\ref{thm:quadrics} by applying Lemma~\ref{points}
to the generic codimension-two linear section of the canonical image
in the proof of Lemma~\ref{sectionC}. For regular surfaces, we also show
that a resolution of the threefold is rationally connected.

Let $Y$ be a smooth minimal projective surface of general type with
birational canonical map. Denote its canonical image by
$\Sigma\subset\PP^{p_g(Y)-1}$ and set
\begin{equation}
       d=\deg\Sigma,\qquad t=\min\{d,K_Y^2-q(Y)\}. \notag
\end{equation}
Throughout this section, we assume that $t<4(p_g(Y)-3)$.
Let $\rho:\widetilde{Y}\to Y$ be a resolution of the canonical map and $|M|$ the
base point free moving part of $\rho^*|K_Y|$. Then $M^2=d$ and
$h^0(\widetilde{Y},M)=p_g(Y)$. Let $\Gamma=\Sigma\cap\Lambda$, where
$\Lambda\simeq\PP^{p_g(Y)-3}$ is a general linear subspace of codimension two.

Let $\varphi_M:\widetilde{Y}\to\Sigma$ be the morphism defined by $|M|$.
Choose a general hyperplane $H\subset\PP^{p_g(Y)-1}$ containing $\Lambda$
and set $C=\varphi_M^{-1}(\Sigma\cap H)\in|M|$.
The unlabeled vertical arrows are inclusions.
\[
\begin{array}{c@{\quad}c@{\quad}c}
 C & \xrightarrow{\ \varphi_M|_C\ } & \Sigma\cap H \\
 \big\downarrow & & \big\downarrow \\
 \widetilde{Y} & \xrightarrow{\ \varphi_M\ } & \Sigma \\
 \big\downarrow\rlap{$\,\scriptstyle\rho$} & & \big\downarrow \\
 Y & \overset{\varphi_{K_Y}}{\dashrightarrow} & \PP^{p_g(Y)-1}.
\end{array}
\]

\begin{lemma}\label{sectionC}
A general member $C\in|M|$ is smooth and integral of genus at least
$d+1$. Moreover,
\begin{equation}
 h_\Sigma(2)\le p_g(Y)+t+1,\qquad
 2p_g(Y)-5\le h_\Gamma(2)\le t-p_g(Y)+2\le3p_g(Y)-11. \notag
\end{equation}
The scheme $B(\Gamma)$ is smooth of dimension one at each point of $\Gamma$.
\end{lemma}

\begin{proof}
By Bertini's theorem, $C$ is smooth and integral. It maps birationally
onto a general hyperplane section of $\Sigma$. Put $A=M|_C$.
Since both $K_{\widetilde{Y}}-\rho^*K_Y$ and $\rho^*K_Y-M$ are effective, we have
\begin{equation}
             \deg A=d,\qquad K_C-2A=(K_{\widetilde{Y}}-M)|_C\ge0 \notag
\end{equation}
up to linear equivalence, by adjunction. Hence $g(C)\ge d+1$. By the restriction
sequence of $C$ and Clifford's theorem applied to $2A$, we obtain
\begin{equation}\label{clifford}
 h_\Sigma(2)\le h^0(\widetilde{Y},2M)
 \le h^0(\widetilde{Y},M)+h^0(C,2A)\le p_g(Y)+d+1.
\end{equation}
Here the first inequality follows by pulling back the quadrics on
$\PP^{p_g(Y)-1}$ to $\widetilde{Y}$. On the other hand, since $\rho^*K_Y-M$ is
effective and $K_Y$ is nef and big, Riemann--Roch and the
Kawamata--Viehweg vanishing theorem \cite[Theorem~2.2]{Laz} give
\begin{equation}
 h^0(\widetilde{Y},2M)\le h^0(Y,2K_Y)=K_Y^2+p_g(Y)-q(Y)+1. \notag
\end{equation}
Together with \eqref{clifford}, this gives $h_\Sigma(2)\le p_g(Y)+t+1$.

For an integral nondegenerate variety $Z\subset\PP^r$ of positive
dimension, restriction to a general hyperplane $H$ gives
\begin{equation}\label{restrict}
                    h_{Z\cap H}(2)\le h_Z(2)-(r+1).
\end{equation}
Indeed, multiplication by the equation of $H$ embeds the degree-one
part of the homogeneous coordinate ring into the kernel of restriction
in degree two. The section spans $H$ by \cite[(1.2)]{Reid90}.
Applying \eqref{restrict} twice to $\Sigma$, we get
\begin{equation}\label{upper}
 h_\Gamma(2)\le h_\Sigma(2)-2p_g(Y)+1
 \le t-p_g(Y)+2\le3p_g(Y)-11.
\end{equation}

Consider first the generic linear section over the function field
of the Grassmannian. It consists of $d$ distinct points spanning
$\PP^{p_g(Y)-3}$ and is in symmetric position by the hyperplane monodromy
theorem \cite[(1.2)]{Reid90}. In particular, the points are in linear
general position. By \cite[Proposition~(1.3)(i)]{Reid90}, any subset of
at most $2p_g(Y)-5$ points imposes independent conditions on quadrics.
Since $h_\Gamma(2)<d$ by \eqref{upper}, we have $h_\Gamma(2)\ge2p_g(Y)-5$.
For Lemma~\ref{points}, the ambient projective space of the generic
section is $\Lambda$. Thus the dimension and number of points are
\[
 n=\dim\Lambda=p_g(Y)-3,\qquad N=\#\Gamma=\deg\Sigma=d.
\]
The number of independent conditions imposed by $\Gamma$ on quadrics in
$\Lambda$ is $h_\Gamma(2)$. Set
\[
 m=h_\Gamma(2)-(2n+1)=h_\Gamma(2)-(2p_g(Y)-5).
\]
The bounds on $h_\Gamma(2)$ give $0\le m\le p_g(Y)-6=n-3$. Also,
$h_\Gamma(2)\le t-p_g(Y)+2$ by \eqref{upper}, so
\[
 N=d\ge t\ge 3p_g(Y)+m-7
   \ge 2p_g(Y)+2m-3=2n+2m+3,
\]
where the last inequality follows from $m\le p_g(Y)-6$.
Therefore Lemma~\ref{points} shows that $B(\Gamma)$ is smooth of dimension
one at every point of the generic section.

To pass to a general complex section, restrict to an open set over which
the incidence of the $d$ points is finite \et\ and evaluation on quadrics
has constant rank. Its kernel then commutes with base change and defines
the family of schemes $B(\Gamma)$. By generic flatness we may assume
this family is flat. The locus where it is smooth of relative dimension
one is open and contains all the marked points in the generic fiber.
The remaining marked points have closed image in the parameter space
by finiteness. Removing that image proves the lemma.
\end{proof}

\begin{lemma}\label{threefold}
There is a unique irreducible component $X$ of $B(\Sigma)$ containing
$\Sigma$. With the reduced structure, $X$ is a threefold, smooth at a
general point of $\Sigma$, and
\begin{equation}
 p_g(Y)-3\le\deg X\le t-2p_g(Y)+4\le2p_g(Y)-9. \notag
\end{equation}
Every projective automorphism preserving $\Sigma$ preserves $X$.
\end{lemma}

\begin{proof}
Note that $B(\Gamma)\subseteq B(\Sigma)\cap\Lambda$, since every quadric
through $\Sigma$ restricts to one through $\Gamma$. By
Lemma~\ref{sectionC}, the right hand side contains a curve through
each point of $\Gamma$. A component of $B(\Sigma)$ not containing
$\Sigma$ meets it in dimension at most one, and this intersection is
disjoint from a general $\Lambda$. As a surface has zero-dimensional
general section by $\Lambda$, there is a component $X$ containing
$\Sigma$ with $\dim X\ge3$.

We first determine the dimension and bound the degree of any such $X$.
Give $X$ the reduced structure and put
$c=\operatorname{codim}_{\PP^{p_g(Y)-1}}X$ and $\delta=\deg X$.
Since $\Sigma\subset X\subseteq B(\Sigma)$,
$X$ is nondegenerate and $I_X(2)=I_\Sigma(2)$. By Reid
\cite[Corollary~(1.4)(i)]{Reid90} and Lemma~\ref{sectionC},
\begin{equation}\label{reidbound}
 \binom{p_g(Y)+1}{2}-\binom{c+2}{2}+\min\{\delta,2c+1\}
 \le h_X(2)=h_\Sigma(2)\le t+p_g(Y)+1 .
\end{equation}
If $\dim X\ge4$, then $c\le p_g(Y)-5$ and $\delta\ge c+1$, since a general
zero-dimensional section spans $\PP^c$. Hence
\begin{equation}
 h_X(2)\ge\binom{p_g(Y)+1}{2}-\binom{c+1}{2}
          \ge5p_g(Y)-10>t+p_g(Y)+1, \notag
\end{equation}
a contradiction. Thus $\dim X=3$ and $c=p_g(Y)-4$.
Substituting in \eqref{reidbound} gives
\begin{equation}
 \min\{\delta,2p_g(Y)-7\}\le t-2p_g(Y)+4\le2p_g(Y)-9 . \notag
\end{equation}
It follows that $\delta\le t-2p_g(Y)+4$ and $2\delta\le 2t-4p_g(Y)+8<t\le d$.
The lower bound $\delta\ge p_g(Y)-3$ follows by taking a general
zero-dimensional section of $X$, which spans $\PP^{p_g(Y)-4}$.

Let $D=X\cap\Lambda$. By Bertini's theorem, $D$ is an integral curve
of degree $\delta$ containing $\Gamma$. As $d>2\delta$, every quadric
through $\Gamma$ contains $D$ by B\'ezout's theorem. Hence
$D\subseteq B(\Gamma)$. For any $P\in\Gamma$ the surjection
\begin{equation}
                    \OO_{B(\Gamma),P}\longrightarrow\OO_{D,P} \notag
\end{equation}
is an isomorphism. Indeed, the source is a regular local ring of
dimension one by Lemma~\ref{sectionC} and the target has dimension
one. In particular $D$ is smooth at $P$. As $D$ is cut out on $X$ by
two linear equations, $\dim T_P X\le\dim T_P D+2=3$. Thus $X$ is smooth
at a general point of $\Sigma$.

If there were two such threefolds, their general sections by $\Lambda$
would agree locally along $\Gamma$. This is impossible since the
intersection of two distinct irreducible threefolds has dimension at
most two. The last assertion follows from uniqueness.
\end{proof}

\begin{lemma}\label{rc}
Suppose that $q(Y)=0$. Let $\mu:W\to X$ be a smooth projective
resolution of the threefold in Lemma~\ref{threefold}, isomorphic over
the smooth locus of $X$.
The pullback of a general hyperplane section to $W$ is a rational
surface. In particular, $W$ is rationally connected.
\end{lemma}

\begin{proof}
Let $T$ be the pullback of a general hyperplane section of $X$.
By Bertini's theorem, $T$ is smooth and maps birationally onto an
integral nondegenerate surface in $\PP^{p_g(Y)-2}$ of degree
$\delta\le 2p_g(Y)-9<2p_g(Y)-6$. Hence $T$ is ruled by
\cite[Lemme~1.4]{Beauville}.

We show that the ruling has rational base. Since $T$ is nef and big on
$W$, the Kawamata--Viehweg vanishing theorem \cite[Theorem~2.2]{Laz}
gives $H^j(W,K_W+T)=0$ for $j>0$. By Serre duality and the restriction
sequence of $T$, we have
\begin{equation}
           H^1(W,\OO_W)\xrightarrow{\ \sim\ }H^1(T,\OO_T). \notag
\end{equation}
Let $C_T$ be the strict transform on $T$ of the corresponding hyperplane
section of $\Sigma$. This is well defined by Lemma~\ref{threefold},
and its normalization is the curve $C$ of Lemma~\ref{sectionC}.
The map $C\to W$ factors through a smooth model of the strict transform
of $\Sigma$, since the lift at the generic point extends over the smooth
curve $C$. This model has irregularity zero since it is birational to $Y$.
Consequently the composite
\begin{equation}
          H^1(W,\OO_W)\longrightarrow H^1(T,\OO_T)
                         \longrightarrow H^1(C,\OO_C) \notag
\end{equation}
is zero. The second arrow is therefore zero.

Suppose that $T$ is ruled over a curve $B$ of positive genus. The ruling
of a minimal model induces a morphism $T\to B$ all of whose fiber
components are rational. As $g(C)\ge d+1$, $C_T$ dominates $B$.
The finite map $C\to B$ induces an injection
$H^1(B,\OO_B)\hookrightarrow H^1(C,\OO_C)$ by the trace map.
This injection factors through the zero map above, a contradiction.
Thus $T$ is rational.

Finally, two general points of $W$ lie on a common smooth rational
surface of this family. Indeed, over the open set of pairs with distinct
images, the hyperplanes containing both images form a projective bundle.
Its projection to the dual space is dominant, since a general section
contains such pairs. The inverse image of the open set of good
hyperplanes is therefore dense and open, and so is its image under the
bundle projection. This proves the rational connectedness of $W$.
\end{proof}

\begin{proof}[Proof of Theorem~\ref{thm:quadrics}]
{\color{black}Taking $Y=S$, the hypothesis gives}
$t\le K_S^2-q(S)<4(p_g(S)-3)$. Hence the result follows from
Lemma~\ref{threefold}.
\end{proof}

\section{Proof of Theorem 1.1}\label{last}

In this section, we complete the proof of Theorem~\ref{main}.
We first prove the following lemma, which enables us to apply the
uniform Jordan theorem to the Galois groups of \et\ covers of $S$.

\begin{lemma}\label{action}
Suppose that $K_S^2<4\chi(S)$. Let $\pi:Y\to S$ be a connected Galois
\et\ cover of degree $d\ge17$ with $q(Y)=0$. Assume that
$G:=\operatorname{Gal}(Y/S)$ is noncyclic. Then there exists a smooth
rationally connected projective variety $W$ of dimension at most three
such that $G$ embeds into $\operatorname{Bir}(W)$.
\end{lemma}

\begin{proof}
Since $\pi$ is \et, $Y$ is minimal of general type, $K_Y^2=dK_S^2$
and $p_g(Y)=d\chi(S)-1$. As $\chi(S)$ and $4\chi(S)-K_S^2$ are
positive integers, we have $p_g(Y)\ge16$ and
\begin{equation}\label{gap}
       4(p_g(Y)-3)-K_Y^2=d\bigl(4\chi(S)-K_S^2\bigr)-16\ge d-16>0 .
\end{equation}

Let $\Sigma\subset\PP^{p_g(Y)-1}$ be the canonical image of $Y$. We claim
that $G$ acts faithfully on $\Sigma$. In fact, for any $1\ne\sigma\in G$,
put $H=\langle\sigma\rangle$. Since $G$ is noncyclic, $1<[G:H]<d$.
Note that $q(Y/H)=0$ since holomorphic one-forms on $Y/H$ pull back
injectively to $Y$. By \et\ descent of canonical forms, we have
\begin{equation}
        0<[G:H]\chi(S)-1=p_g(Y/H)=\dim H^0(Y,K_Y)^H<p_g(Y). \notag
\end{equation}
Thus $\sigma$ does not act by a scalar. If $\sigma$ fixed $\Sigma$
pointwise, the irreducible variety $\Sigma$ would be contained in a
single projective eigenspace of $\sigma$, which is impossible since
$\Sigma$ spans $\PP^{p_g(Y)-1}$. This proves the claim.

Let $T$ be a smooth projective model of $\Sigma$. Then
$G\hookrightarrow\operatorname{Bir}(T)$. Resolving the dominant rational map
$Y\dashrightarrow T$ and pulling back holomorphic one-forms, we get
$q(T)\le q(Y)=0$. If $\dim\Sigma=1$, then $T\simeq\PP^1$ and we take $W=T$.

Suppose now that $\dim\Sigma=2$. Denote by $e$ the degree
of the canonical map. By
\cite[Lemme~1.2]{Beauville} and \eqref{gap}, $e\deg\Sigma\le K_Y^2<4(p_g(Y)-3)$.
If $e\ge2$, then $\deg\Sigma<2(p_g(Y)-3)<2(p_g(Y)-1)-2$. Hence $T$ is ruled by
\cite[Lemme~1.4]{Beauville}. Since $q(T)=0$, $T$ is rational and
we can again take $W=T$.

It remains to consider the case where $e=1$. Since $\deg\Sigma<4(p_g(Y)-3)$, by
Lemma~\ref{threefold} there is a unique threefold component $X$ of
$B(\Sigma)$ containing $\Sigma$. Hence $G$ preserves $X$ and acts
faithfully on it since it does so on $\Sigma$. Let $\mu:W\to X$ be
a smooth projective resolution which is an isomorphism over the smooth
locus of $X$. By Lemma~\ref{rc}, $W$ is rationally connected. Now
$\sigma\mapsto\mu^{-1}\sigma\mu$ gives the required embedding
$G\hookrightarrow\operatorname{Bir}(W)$.
\end{proof}

\begin{proof}[Proof of Theorem~\ref{main}]
We distinguish the following two cases.

\partproof{\bf Case I. Condition \eqref{N} holds}

Suppose that ${\color{black}\pi_1^{\alg}(S)}$ is infinite. Then there exist connected Galois
\et\ covers $Y_i\to S$ with groups $G_i$ of orders tending to infinity.
Indeed, any finite set of distinct elements of a profinite group can
be separated in a finite quotient by intersecting finitely many open
normal subgroups.

We claim that $[G_i:A_i]\to\infty$ for any choice of abelian subgroups
$A_i\subseteq G_i$. Otherwise, after passing to a subsequence, the
degrees of $Y_i/A_i\to S$ would be bounded. Since $\pi_1^{\mathrm{top}}(S)$
is finitely generated, it has only finitely many permutation
representations of bounded degree. Thus we may assume that all the
covers $Y_i/A_i\to S$ are isomorphic to a fixed cover $Z\to S$.
The abelian Galois covers $Y_i\to Z$ induce surjections
$H_1(Z,\mathbb{Z})\twoheadrightarrow A_i$. By \eqref{N}, $q(Z)=0$. Hence
$H_1(Z,\mathbb{Z})$ is a finitely generated abelian group of rank $2q(Z)=0$
and is finite. This contradicts $|A_i|=|G_i|/[G_i:A_i]\to\infty$.

In particular, $G_i$ is noncyclic for $i$ sufficiently large.
Since $q(Y_i)=0$ by \eqref{N} and $|G_i|\ge17$ for such $i$,
Lemma~\ref{action} gives an embedding $G_i\hookrightarrow\operatorname{Bir}(W_i)$,
where $W_i$ is rationally connected of dimension at most three.
By the uniform Jordan theorem of Prokhorov and Shramov
\cite[Theorem~1.8]{PS}, in its unconditional form
\cite[Corollary~1.5]{Birkar}, $G_i$ contains an abelian subgroup
of index bounded in terms of $\dim W_i$ alone. Taking the maximum
of the three bounds gives a bound independent of $i$, contradicting
the above claim. This proves (1).

\vspace{2ex}
\partproof{\bf Case II. Condition \eqref{N} does not hold}

In this case $S$ has an irregular \et\ cover. By Mendes Lopes and
Pardini \cite[Proposition~5.3.3 and its proof, p.~373]{MP11}, there are
a connected finite \et\ cover $Y\to S$ and an Albanese fibration
$f:Y\to B_0$ inducing an exact sequence
\begin{equation}
 1\longrightarrow K\longrightarrow{\color{black}\pi_1^{\alg}(Y)}
       \xrightarrow{\,f_*\,}{\color{black}\pi_1^{\alg}(B_0)}\longrightarrow1,\qquad |K|\le2. \notag
\end{equation}
Note that $g(B_0)\ge1$, since $B_0$ maps nontrivially to $\operatorname{Alb}(Y)$.

Fix compatible base points and regard ${\color{black}\pi_1^{\alg}(Y)}$ as an open subgroup
of ${\color{black}\pi_1^{\alg}(S)}$. Since $K$ is finite, there exists an open normal subgroup
$U$ of ${\color{black}\pi_1^{\alg}(S)}$ contained in ${\color{black}\pi_1^{\alg}(Y)}$ with $U\cap K=1$. Let $S'\to S$
be the corresponding connected Galois \et\ cover and $\pi:S'\to Y$
the induced morphism. Then $(f\pi)_*$ is injective, since its kernel
is $U\cap K=1$.

Let $S'\xrightarrow{\,f'\,}B\xrightarrow{\,h\,}B_0$ be the Stein
factorization of $f\pi$. Then $B$ is a smooth projective curve and
$g(B)\ge1$ by the Hurwitz formula. Since $f'$ has connected fibers,
$f'_*$ is surjective by \mbox{\cite[Expos\'e IX, Corollaire~6.11]{SGA1}}.
It is also injective since $h_*f'_*=(f\pi)_*$ is injective. Thus
$f'_*$ is an isomorphism. As $g(B)\ge1$, ${\color{black}\pi_1^{\alg}(B)}$ is infinite, and hence
so is ${\color{black}\pi_1^{\alg}(S)}$. This completes the proof.
\end{proof}

{\color{black}
\noindent\textbf{Declaration on the use of AI.}
The authors used AI to help refine some of their ideas,
to work out certain details of the proofs, to check calculations
and to improve the English exposition. The authors independently
verified the mathematical arguments and take full responsibility
for the final manuscript.}


\medskip
\begingroup
\small

\noindent Xiang Chen\\
School of Mathematical Sciences, Beihang University, 9 Nansan Street,
Shahe Higher Education Park, Changping, Beijing 102206, China\\
Email: \texttt{SY2509110@buaa.edu.cn} \par

\medskip
\noindent Yifan Chen\\
School of Mathematical Sciences, Beihang University, 9 Nansan Street,
Shahe Higher Education Park, Changping, Beijing 102206, China\\
Email: \texttt{chenyifan1984@buaa.edu.cn} \par

\medskip
\noindent Songbo Ling\\
School of Mathematics, Shandong University, Jinan 250100, China\\
Email: \texttt{lingsongbo@sdu.edu.cn} \par

\medskip
\noindent Han Zhang\\
School of Mathematical Sciences, Beihang University, 9 Nansan Street,
Shahe Higher Education Park, Changping, Beijing 102206, China\\
Email: \texttt{zh20010209@buaa.edu.cn} \par

\endgroup
\end{document}